\documentclass{amsart}
\usepackage{amsmath,amssymb,amsthm,mathtools}
\usepackage[colorlinks=true,linkcolor=blue,citecolor=red,urlcolor=blue]{hyperref}
\hypersetup{pdftitle={Canonical modules of harmonic algebras},pdfauthor={Sora Miyashita}}
\theoremstyle{plain}
\newtheorem{thm}{Theorem}[section]
\newtheorem{lem}[thm]{Lemma}

\newtheorem{cor}[thm]{Corollary}
\newtheorem{conj}[thm]{Conjecture}
\theoremstyle{remark}

\newcommand{\kk}{\Bbbk}
\newcommand{\Harm}{\mathcal H}
\newcommand{\Hint}{\overline{\mathcal H}}
\newcommand{\Aint}{\overline{A}}
\newcommand{\Rees}{\mathcal R}
\newcommand{\Rint}{\overline{\mathcal R}}
\DeclareMathOperator{\Hilb}{Hilb}
\DeclareMathOperator{\ord}{ord}
\DeclareMathOperator{\inter}{int}
\DeclareMathOperator{\Span}{span}

\DeclareMathOperator{\Ext}{Ext}
\title[Canonical modules of harmonic algebras]{Canonical modules of harmonic algebras}
\author[S. Miyashita]{Sora Miyashita}
\address{Department of Pure and Applied Mathematics, Graduate School of Information
Science and Technology, The University of Osaka, Osaka, Japan}
\email[S. Miyashita]{u804642k@ecs.osaka-u.ac.jp}
\date{}
\begin{document}
\begin{abstract}
We prove the canonical module part of the Reiner--Rhoades conjecture for finitely generated Cohen--Macaulay harmonic algebras. For a lattice polytope, the interior ideal is formed from the lattice points in the relative interiors of its positive dilates. The canonical module is isomorphic to this ideal with its harmonic degrees raised by the dimension of the polytope.
This also proves the graded Ehrhart reciprocity conjectured by Reiner and Rhoades. The proof rests on a result relating the canonical modules of extended Rees algebras and associated graded rings.
\end{abstract}

\maketitle
\section{Introduction}\label{sec:intro}
Let $P\subseteq\mathbb R^N$ be a lattice polytope and $\kk$ a field of characteristic zero. Set $\mathcal Z_m=mP\cap\mathbb Z^N$ and $\mathcal Z_m^\circ=\inter(mP)\cap\mathbb Z^N$, where $\inter$ denotes relative interior. The \emph{Ehrhart ring} $A_P$ is the $\kk$-subalgebra of $\kk[y_0,X_1^{\pm1},\ldots,X_N^{\pm1}]$ spanned by the monomials $y_0^mX^{\mathbf z}$ with $m\ge0$ and $\mathbf z\in\mathcal Z_m$, where $X^{\mathbf z}=X_1^{z_1}\cdots X_N^{z_N}$. This span is closed under multiplication since $\mathcal Z_m+\mathcal Z_n\subseteq\mathcal Z_{m+n}$. The ring $A_P$ is Cohen--Macaulay. In the grading by $m$, its canonical module $\omega_{A_P}$ is isomorphic to the ideal $\Aint_P$ generated by the monomials $y_0^mX^{\mathbf z}$ with $m\ge1$ and $\mathbf z\in\mathcal Z_m^\circ$~\cite[Theorem~6.3.5]{BH}.

For a finite set $\mathcal Z\subseteq\kk^N$, let $I(\mathcal Z)$ be the ideal of polynomials in $\kk[x_1,\ldots,x_N]$ vanishing on $\mathcal Z$. Let $\operatorname{gr}I(\mathcal Z)$ be the ideal generated by the highest-degree homogeneous parts of the nonzero elements of $I(\mathcal Z)$. The \emph{harmonic space} $V_{\mathcal Z}\subseteq\kk[y_1,\ldots,y_N]$ is the common kernel of the differential operators $f(\partial_{y_1},\ldots,\partial_{y_N})$ for $f\in\operatorname{gr}I(\mathcal Z)$~\cite[Definition~2.10 and (52)]{RR}.

Reiner and Rhoades~
\cite{RR}
define the harmonic algebra and its interior ideal by
\[
 \Harm_P=\bigoplus_{m\ge0}y_0^mV_{\mathcal Z_m},\qquad \Hint_P=\bigoplus_{m\ge1}y_0^mV_{\mathcal Z_m^\circ}.
\]
Their Hilbert series are $\mathrm E_P(t,q)$ and $\overline{\mathrm E}_P(t,q)$. Here $t$ records the \emph{dilation degree} $m$ and $q$ records the \emph{harmonic degree}, the total degree in $y_1,\ldots,y_N$. At $q=1$ these specialize to the Hilbert series of $A_P$ and $\Aint_P$, respectively, since $\dim_\kk V_{\mathcal Z}=|\mathcal Z|$.


Reiner and Rhoades conjectured that both $q$-Ehrhart series are rational and satisfy a $q$-analogue of Ehrhart reciprocity~\cite[Conjecture~1.1]{RR}. To explain these properties algebraically, they formulated the following conjecture on the harmonic algebra and its interior ideal.

\begin{conj}[{\cite[Conjecture~5.5]{RR}}]\label{conj:RR}
Let $P$ be a lattice polytope and take $\kk=\mathbb R$. Then
\begin{enumerate}
\item[\textup{(i)}] $\Harm_P$ is finitely generated,
\item[\textup{(ii)}] $\Harm_P$ is Cohen--Macaulay, and
\item[\textup{(iii)}] the canonical module $\omega_{\Harm_P}$ is isomorphic to $\Hint_P$ up to a bigraded shift.
\end{enumerate}
\end{conj}

The conjecture holds for antiblocking polytopes and order polytopes~\cite[Proposition~5.7 and Theorem~5.8]{RR}. The canonical module formula is also known for unimodular zonotopes over $\mathbb C$~\cite[Theorem~1.5]{CP} and for type~$A$ alcoved polytopes in characteristic zero~\cite[Theorems~1.2 and~1.3]{KMT}. Part~\textup{(i)} fails for some lattice triangles~\cite[Corollary~1.5]{Cav}.

In this paper, we prove \textup{(iii)} under \textup{(i)} and \textup{(ii)} and compute the shift in characteristic zero.

\begin{thm}\label{thm:main}
Let $P$ be a lattice polytope of dimension $d$, with interiors taken in its affine span. If $\Harm_P$ is finitely generated and Cohen--Macaulay, then $\omega_{\Harm_P}\cong\Hint_P(0,-d)$ as bigraded $\Harm_P$-modules. Moreover, the two Hilbert series are rational and satisfy
\[q^d\overline{\mathrm E}_P(t,q)=(-1)^{d+1}\mathrm E_P(t^{-1},q^{-1}).\]
\end{thm}

Theorem~\ref{thm:main} proves the canonical module assertion of Conjecture~\ref{conj:RR}.
From this formula we deduce the reciprocity identity in~\cite[Conjecture~1.1(iii)]{RR}.
We show Theorem~\ref{thm:main}
for rational polytopes over arbitrary fields~(see Corollary~\ref{cor:canonical-rees}).
Moreover, we prove this result by a commutative algebra argument using extended Rees algebras and associated graded rings~(see Theorem \ref{thm:rees}).

\section{Harmonic spaces and the order filtration}\label{sec:exp}
In this section, we construct the harmonic algebra and its interior ideal over an arbitrary field using the order filtration at the torus identity. Over $\mathbb C$, Cavey identified the harmonic algebra of a lattice polytope $P$ with $\operatorname{gr}_F A_P$ for this filtration~\cite[Theorem~1.2]{Cav}.

Let $\kk$ be a field. Set $\mathbf y=(y_1,\ldots,y_N)$ and $\mathbf 1=(1,\ldots,1)$. For $g\ne0$ in $\kk[[\mathbf y]]$, let $\beta(g)$ be its first nonzero homogeneous part and $\ord g$ the degree of $\beta(g)$. Set $\beta(0)=0$ and $\ord 0=\infty$. For a finite set $\mathcal Z\subseteq\mathbb Z^N$, set
\[
 E_{\mathcal Z}=\Span_\kk\{X^{\mathbf z}:\mathbf z\in\mathcal Z\}\subseteq\kk[X_1^{\pm1},\ldots,X_N^{\pm1}],\qquad
 V_{\mathcal Z}=\Span_\kk\{\beta(f(\mathbf 1+\mathbf y)):f\in E_{\mathcal Z}\}.
\]
The substitution $X_i\mapsto1+y_i$ is defined on Laurent polynomials because each $1+y_i$ is a unit. Its restriction to polynomials is a change of variables, so clearing negative exponents proves injectivity on Laurent polynomials as well. In characteristic zero the substitution $y_i\mapsto\exp(y_i)-1$ fixes the lowest homogeneous parts, since its linear part is the identity. It sends $(\mathbf 1+\mathbf y)^{\mathbf z}$ to $\exp(\mathbf z\cdot\mathbf y)$~\cite[Proposition~3.1 and Lemma~3.2]{Cav}. We thus recover the harmonic space from Section~\ref{sec:intro}~\cite[Corollary~4.4 and Lemma~4.6]{RR}.

Set $F^jE_{\mathcal Z}=\{f\in E_{\mathcal Z}:\ord f(\mathbf 1+\mathbf y)\ge j\}$ for $j\ge0$.

\begin{lem}\label{lem:order-filtration}
Taking the degree-$j$ part of $f(\mathbf 1+\mathbf y)$ induces an isomorphism $F^jE_{\mathcal Z}/F^{j+1}E_{\mathcal Z}\cong[V_{\mathcal Z}]_j$. The spaces $F^jE_{\mathcal Z}$ vanish for $j\gg0$, and $\dim_\kk V_{\mathcal Z}=|\mathcal Z|$.
\end{lem}
\begin{proof}
The degree-$j$ map on $F^jE_{\mathcal Z}$ has kernel $F^{j+1}E_{\mathcal Z}$. Its nonzero values are the lowest parts of degree $j$, which span $[V_{\mathcal Z}]_j$.

For nonempty $\mathcal Z$ choose $\mathbf b\in\mathbb Z_{\ge0}^N$ with $\mathbf b+\mathcal Z\subseteq\mathbb Z_{\ge0}^N$. For $0\ne f\in E_{\mathcal Z}$ the polynomial $(X^{\mathbf b}f)(\mathbf 1+\mathbf y)$ has degree at most $\max_{\mathbf z\in\mathcal Z}\sum_i(b_i+z_i)$. Since $(\mathbf 1+\mathbf y)^{\mathbf b}$ is a unit, the same bound holds for the order of $f(\mathbf 1+\mathbf y)$. This gives $F^jE_{\mathcal Z}=0$ for $j\gg0$. Taking dimensions of the successive quotients gives $\dim_\kk V_{\mathcal Z}=\dim_\kk E_{\mathcal Z}=|\mathcal Z|$. For $\mathcal Z=\varnothing$ these assertions hold with $E_{\mathcal Z}=V_{\mathcal Z}=0$.
\end{proof}

Let $P\subseteq\mathbb R^N$ be a rational polytope of dimension $d$. Set $\mathcal Z_m=mP\cap\mathbb Z^N$ and $\mathcal Z_m^\circ=\inter(mP)\cap\mathbb Z^N$, where $\inter(mP)$ is the relative interior. Its \emph{harmonic algebra} and \emph{interior ideal} are
\[ \Harm_P=\bigoplus\nolimits_{m\ge0}y_0^mV_{\mathcal Z_m},\qquad \Hint_P=\bigoplus\nolimits_{m\ge1}y_0^mV_{\mathcal Z_m^\circ}, \]
where $V_\varnothing=0$. Give $y_0$ degree $(1,0)$ and $y_1,\ldots,y_N$ degree $(0,1)$. In $[\Harm_P]_{(m,j)}=y_0^m[V_{\mathcal Z_m}]_j$, the dilation degree $m$ specifies the dilate and the harmonic degree $j$ is the total degree in $\mathbf y$. For shifts we use $[M(a,b)]_{(m,j)}=M_{(m+a,j+b)}$.

For finite lattice point sets $\mathcal Z$ and $\mathcal Z'$, inclusion $\mathcal Z\subseteq\mathcal Z'$ gives $V_{\mathcal Z}\subseteq V_{\mathcal Z'}$. Also $E_{\mathcal Z}E_{\mathcal Z'}\subseteq E_{\mathcal Z+\mathcal Z'}$, and $\beta(fg)=\beta(f)\beta(g)$ gives $V_{\mathcal Z}V_{\mathcal Z'}\subseteq V_{\mathcal Z+\mathcal Z'}$ (cf.~\cite[Theorem~1.4 and Lemma~5.3]{RR}). For $m\ge0$ and $n>0$, we have $\mathcal Z_m+\mathcal Z_n\subseteq\mathcal Z_{m+n}$ and $\mathcal Z_m+\mathcal Z_n^\circ\subseteq\mathcal Z_{m+n}^\circ$. Thus $\Harm_P$ is a bigraded subalgebra of $\kk[y_0,\mathbf y]$ with bihomogeneous ideal $\Hint_P$.

Let $C_P$ be the cone over $P$. Each extremal ray has a lattice generator, obtained by clearing the denominators of $(1,v)$ at the corresponding vertex $v$. By Gordan's lemma, $C_P\cap\mathbb Z^{N+1}$ is finitely generated. It is saturated because, for $u\in\mathbb Z^{N+1}$ and an integer $n>0$, $nu\in C_P$ gives $u\in C_P$. Its semigroup ring is the normal Ehrhart ring $A_P=\bigoplus_{m\ge0}A_m$, where $A_m=y_0^mE_{\mathcal Z_m}$. The ring is Cohen--Macaulay~\cite[Theorem~6.3.5]{BH}, and its dimension is $\dim C_P=d+1$. The same theorem gives the graded canonical ideal
\[
 \Aint_P=\bigoplus_{m\ge1}y_0^mE_{\mathcal Z_m^\circ},
\]
since the relative interior lattice points of $C_P$ at height $m>0$ are precisely the pairs $(m,u)$ with $u\in\mathcal Z_m^\circ$. By Lemma~\ref{lem:order-filtration}, $\Harm_P$ and $A_P$ have the same Hilbert series in dilation degree. Thus $\dim\Harm_P=d+1$ if $\Harm_P$ is finitely generated.

Let $F=(F^jA)_{j\in\mathbb Z}$ be a decreasing multiplicative filtration of a graded ring $A$ by homogeneous ideals, with $F^jA=A$ for $j\le0$. For a homogeneous ideal $I\subseteq A$, set $F^jI=I\cap F^jA$. With $\pi$ of bidegree $(0,-1)$, define
\[
 \mathcal R_F(I)=\bigoplus_{j\in\mathbb Z}(F^jI)\pi^{-j}\subseteq I[\pi^{\pm1}],\qquad
 \operatorname{gr}_F I=\bigoplus_{j\ge0}F^jI/F^{j+1}I.
\]
For $I=A$ we have the extended Rees ring $\mathcal R=\mathcal R_F(A)$ and the associated graded ring $\operatorname{gr}_F A$~(see \cite{Vas}). The inclusion $A[\pi]\subseteq\mathcal R$ gives $\mathcal R[\pi^{-1}]=A[\pi^{\pm1}]$. Evaluation at $\pi=1$ identifies $\mathcal R/(\pi-1)\mathcal R$ with $A$ in the original grading.

The coefficients of $\pi^{-j}$ in $\mathcal R\cap I[\pi^{\pm1}]$ form $F^jI$. In $\pi\mathcal R_F(I)$ they form $F^{j+1}I$. We obtain~\cite[Lemma~2.1(1)--(3)]{AVV}
\begin{equation}\label{eq:rees-fibers}
 \mathcal R_F(I)=\mathcal R\cap I[\pi^{\pm1}],\qquad \mathcal R_F(I)/\pi\mathcal R_F(I)\cong\operatorname{gr}_F I.
\end{equation}
Since $\pi$ acts invertibly on $I[\pi^{\pm1}]$, the first identity gives $\pi\mathcal R\cap\mathcal R_F(I)=\pi\mathcal R_F(I)$. Thus $\operatorname{gr}_F I\to\operatorname{gr}_F A$ is injective.

The \emph{order filtration} on $A_P$ has $F^jA_P=\bigoplus_{m\ge0}y_0^mF^jE_{\mathcal Z_m}$ for $j\ge0$ and $F^jA_P=A_P$ for $j<0$. Orders add under multiplication, and Lemma~\ref{lem:order-filtration} gives $F^jA_P\cap A_m=0$ for $j\gg0$ when $m$ is fixed. For $m\ge1$ and $j\ge0$ the induced filtration on $\Aint_P$ has $[F^j\Aint_P]_m=y_0^mF^jE_{\mathcal Z_m^\circ}$.

Set $\Rees_P=\mathcal R_F(A_P)$ and $\Rint_P=\mathcal R_F(\Aint_P)$. Then $\Rees_P[\pi^{-1}]=A_P[\pi^{\pm1}]$. By~\eqref{eq:rees-fibers} and Lemma~\ref{lem:order-filtration},
\[
 \Rees_P/\pi\Rees_P\cong\operatorname{gr}_F A_P\cong\Harm_P,\qquad
 \Rint_P/\pi\Rint_P\cong\operatorname{gr}_F\Aint_P\cong\Hint_P.
\]
In both cases $y_0^mf\pi^{-j}$ maps to $y_0^m[f(\mathbf 1+\mathbf y)]_j$, using the degree-$j$ part of the expansion. Multiplicativity of lowest parts gives the product on $\Harm_P$. The map from $\Rint_P/\pi\Rint_P$ to $\Rees_P/\pi\Rees_P$ identifies with the inclusion $\Hint_P\subseteq\Harm_P$.

We determine the harmonic shift by localizing where the interior ideal is free of rank one.

\begin{lem}\label{lem:harmonic-chart}
Suppose $P\subseteq\mathbb R^d$ is full-dimensional. For all sufficiently large $r$, the element $s=y_0^r$ belongs to $\Hint_P$ and
\begin{equation}\label{eq:chart}
 (\Harm_P)_s=\kk[y_0^{\pm1},y_1,\ldots,y_d],\qquad (\Hint_P)_s=(\Harm_P)_s.
\end{equation}
\end{lem}
\begin{proof}
For $r\gg0$, there are lattice points $v,v+e_1,\ldots,v+e_d$ in $\inter(rP)$, where $e_1,\ldots,e_d$ are the coordinate vectors. Indeed, $rP$ contains a lattice translate of the unit cube in its interior for every sufficiently large $r$. The Laurent polynomials $X^v$ and $X^{v+e_i}-X^v$ then belong to $E_{\mathcal Z_r^\circ}$ and give the lowest parts $1$ and $y_i$ at $\mathbf 1$. Thus $s=y_0^r$ and $sy_i$ belong to $\Hint_P$. Hence $1\in(\Hint_P)_s$ and $y_i\in(\Harm_P)_s$. Since $y_0^{r+1}\in\Harm_P$, we have $y_0=y_0^{r+1}/s$ in $(\Harm_P)_s$. Its $r$-th power is $s$, so $y_0$ is a unit. This gives~\eqref{eq:chart}.
\end{proof}

\section{Canonical modules under the Rees construction}\label{sec:canonical}
In this section, we prove Theorem~\ref{thm:main} using the extended Rees ring of the order filtration.

A Noetherian local ring $(B,\mathfrak m)$ containing a field is \emph{cohomologically full} if every surjection $(C,\mathfrak n)\twoheadrightarrow(B,\mathfrak m)$ of Noetherian local rings of the same characteristic with nilpotent kernel induces surjections $H^i_{\mathfrak n}(C)\to H^i_{\mathfrak m}(B)$ for all $i\ge0$~\cite[Definition~1.1]{DDM}. It is known that every Cohen--Macaulay local ring is cohomologically full~\cite[Remark~2.5(4)]{DDM}.

We now state the main algebraic result of the paper.

\begin{thm}\label{thm:rees}
Let $A=\bigoplus_{m\ge0}A_m$ be a finitely generated normal graded domain over $A_0=\kk$, where $\kk$ is a field. Let $F=(F^jA)_{j\in\mathbb Z}$ be a decreasing filtration by homogeneous ideals, with $F^jA=A$ for $j\le0$ and $F^iA\cdot F^jA\subseteq F^{i+j}A$ for all $i,j$. Suppose that for each $m$ we have $F^jA\cap A_m=0$ for $j\gg0$, and that $\operatorname{gr}_F A$ is a finitely generated domain. Then we have:
\begin{enumerate}
\item[\textup{(i)}] $\mathcal R$ is a finitely generated normal domain;
\item[\textup{(ii)}] Suppose $I\subseteq A$ is a homogeneous ideal isomorphic to $\omega_A$ as a graded $A$-module. There is an integer $\alpha$ for which $\omega_{\mathcal R}\cong\mathcal R_F(I)(0,\alpha)$ as bigraded $\mathcal R$-modules;
\item[\textup{(iii)}] For this $\alpha$ there is a bihomogeneous injection $\iota\colon(\operatorname{gr}_F I)(0,\alpha-1)\hookrightarrow\omega_{\operatorname{gr}_F A}$. If $\mathfrak p$ is a prime of $\operatorname{gr}_F A$ and $(\operatorname{gr}_F A)_{\mathfrak p}$ is cohomologically full, then $\iota_{\mathfrak p}$ is an isomorphism. In particular, $\iota$ is an isomorphism on the Cohen--Macaulay locus of $\operatorname{gr}_F A$.
\end{enumerate}
\end{thm}
\begin{proof}
\textup{(i)}
Lift bihomogeneous generators of $\mathcal R/\pi\mathcal R\cong\operatorname{gr}_F A$ to $g_1,\ldots,g_s\in\mathcal R$ and set $B=\kk[\pi,g_1,\ldots,g_s]$. In bidegree $(m,j)$, the equality $\mathcal R=B+\pi\mathcal R$ reads $\mathcal R_{(m,j)}=B_{(m,j)}+\pi\mathcal R_{(m,j+1)}$. For fixed $m$, the space $\mathcal R_{(m,j)}=(F^jA\cap A_m)\pi^{-j}$ vanishes for large $j$. Descending induction gives $\mathcal R_{(m,j)}=B_{(m,j)}$ for each $j$. Thus $\mathcal R=B$.

The ring $\mathcal R$ is a subring of the domain $A[\pi^{\pm1}]$, so $\pi$ is regular on $\mathcal R$. Let $\mathcal R_\pi=\mathcal R[\pi^{-1}]$ be the localization at the powers of $\pi$. Since $\mathcal R/\pi\mathcal R\cong\operatorname{gr}_F A$ is reduced and $\mathcal R_\pi=A[\pi^{\pm1}]$ is normal, $\mathcal R$ is normal by~\cite[Lemma~(16.24)]{BV}.

\textup{(ii)}
Identify $\omega_A$ with $I$. Since $\mathcal R$ is normal, $\omega_{\mathcal R}$ is reflexive of rank one~\cite[(1.6), (1.7) and (1.10)]{Aoy}.

Present $\mathcal R$ by $S=\kk[u,x_1,\ldots,x_s]$ with $u\mapsto\pi$ and $x_i\mapsto g_i=a_i\pi^{-j_i}$, giving each variable the bidegree of its image. In $S_u$ set $z_i=u^{j_i}x_i$ and $T=\kk[z_1,\ldots,z_s]$. We have $S_u=T[u^{\pm1}]$ with every $z_i$ in second degree zero. The localized map sends $z_i$ to $a_i$ and $u$ to $\pi$. In second degree zero it restricts to the surjection $T\twoheadrightarrow A$. The Laurent extension of this presentation gives $\mathcal R_\pi=A[\pi^{\pm1}]\cong A\otimes_T S_u$. Then $\mathcal R$ and $\mathcal R_\pi$ have the same fraction field, so $\dim\mathcal R=\dim A+1$. Since $\dim S=\dim T+1$, we have $c=\dim S-\dim\mathcal R=\dim T-\dim A$.

The canonical shifts are the negatives of the sums of the variable bidegrees~\cite[Definition~13.36]{MS}. Thus we have
$\omega_S\cong S\Bigl(-\sum_i\deg a_i,\,1-\sum_i j_i\Bigr)$
and
$\omega_T\cong T\Bigl(-\sum_i\deg a_i,\,0\Bigr)$.
Since $u$ is a unit of bidegree $(0,-1)$ in $S_u$, we can remove the shift in the second degree by multiplying by $u^{1-\sum_i j_i}$. Hence
$(\omega_S)_u\cong \omega_T\otimes_T S_u$.

Localizing a bigraded free $S$-resolution of $\mathcal R$ at $u$ gives a free $S_u$-resolution of $\mathcal R_\pi$ because $u$ maps to $\pi$. Localization commutes with Hom from each finite free term and with cohomology.
Thus we have
\[
 (\omega_{\mathcal R})_\pi\cong\bigl(\Ext^c_S(\mathcal R,\omega_S)\bigr)_u
 \cong\Ext^c_{S_u}(\mathcal R_\pi,(\omega_S)_u).
\]
Another free $S_u$-resolution of $\mathcal R_\pi\cong A\otimes_T S_u$ is obtained by tensoring a graded free $T$-resolution of $A$ with the flat $T$-algebra $S_u$. Using $(\omega_S)_u\cong\omega_T\otimes_T S_u$, apply
\cite[Theorem~7.11]{Mat} to each finite free term. Cohomology commutes with this flat base change, so
\[
 \Ext^c_{S_u}(\mathcal R_\pi,(\omega_S)_u)
 \cong\Ext^c_T(A,\omega_T)\otimes_T S_u
 \cong\Ext^c_T(A,\omega_T)[\pi^{\pm1}].
\]
Since $\Ext_T^c(A,\omega_T)\cong\omega_A\cong I$, these isomorphisms identify $(\omega_{\mathcal R})_\pi$ with $I[\pi^{\pm1}]$ in both degrees. The module $\omega_{\mathcal R}$ is torsion-free, so this realizes it as a fractional ideal of $\mathcal R$.

Let $\mathcal R_{(\pi)}$ denote localization at the height-one prime $(\pi)$. The other height-one primes of $\mathcal R$ correspond to those of $\mathcal R_\pi$. For any reflexive fractional ideal $L$, intersecting the height-one localizations of $L$ and of $L_\pi$ gives $L=L_\pi\cap L_{(\pi)}$~\cite[Section~7.3, p.~315, (i) and (v)]{BH}. In particular,
\begin{equation}\label{eq:rees-intersection}
 \mathcal R=A[\pi^{\pm1}]\cap\mathcal R_{(\pi)}.
\end{equation}
The ring $\mathcal R_{(\pi)}$ is a discrete valuation ring with uniformizer $\pi$. Choose $\alpha\in\mathbb Z$ such that $(\omega_{\mathcal R})_{(\pi)}=\pi^\alpha\mathcal R_{(\pi)}$. The formula with $L=\omega_{\mathcal R}$ now gives
\[
 \pi^{-\alpha}\omega_{\mathcal R}=I[\pi^{\pm1}]\cap\mathcal R_{(\pi)}=I[\pi^{\pm1}]\cap\mathcal R=\mathcal R_F(I),
\]
where the last two equalities use~\eqref{eq:rees-intersection} and~\eqref{eq:rees-fibers}. Multiplication by $\pi^\alpha$ gives the required bigraded isomorphism.

\textup{(iii)}
Set $M=\Ext_S^{c+1}(\mathcal R,\omega_S)$ using the presentation in~\textup{(ii)}. As $(\pi)$ has height one in $\mathcal R$, $\operatorname{gr}_F A\cong\mathcal R/\pi\mathcal R$ has codimension $c+1$ in $S$. Its canonical module is $\Ext_S^{c+1}(\operatorname{gr}_F A,\omega_S)$~\cite[Definition~13.36]{MS}. Multiplication by $\pi$ has bidegree $(0,-1)$, so it gives the short exact sequence $0\to\mathcal R(0,1)\xrightarrow{\pi}\mathcal R\to\operatorname{gr}_F A\to0$. Applying $\Ext_S^\bullet(-,\omega_S)$ gives
\[
 \omega_{\mathcal R}\xrightarrow{\pi}\omega_{\mathcal R}(0,-1)\xrightarrow{\delta}\omega_{\operatorname{gr}_F A}\longrightarrow M\xrightarrow{\pi}M(0,-1).
\]
The two multiplication maps arise from the first map of the short exact sequence. Taking the cokernel of the first and the kernel of the last gives
\begin{equation}\label{eq:canonical-specialization}
 0\longrightarrow (\omega_{\mathcal R}/\pi\omega_{\mathcal R})(0,-1)
 \longrightarrow \omega_{\operatorname{gr}_F A}
 \longrightarrow (0:_M\pi)\longrightarrow 0.
\end{equation}
By \textup{(ii)} and~\eqref{eq:rees-fibers}, we have
$(\omega_{\mathcal R}/\pi\omega_{\mathcal R})(0,-1)\cong(\mathcal R_F(I)/\pi\mathcal R_F(I))(0,\alpha-1)\cong(\operatorname{gr}_F I)(0,\alpha-1)$.
Under these isomorphisms, the map induced by $\delta$ is $\iota$.

Suppose $(\operatorname{gr}_F A)_{\mathfrak p}$ is cohomologically full. Let $\mathfrak q$ be the inverse image of $\mathfrak p$ in $S$. Localizing~\eqref{eq:canonical-specialization} at $\mathfrak p$ gives $\operatorname{coker}(\iota_{\mathfrak p})\cong(0:_{M_{\mathfrak q}}\pi)$. Thus it suffices to show that multiplication by $\pi$ on $M_{\mathfrak q}$ is injective.

Set $R=\mathcal R_{\mathfrak q}$ and $\mathfrak n=\mathfrak qR$. For each $r\ge1$, $R/\pi^rR\to R/\pi R$ has kernel $\pi R/\pi^rR$, whose $r$th power is zero. Since $R/\pi R\cong(\operatorname{gr}_F A)_{\mathfrak p}$, cohomological fullness gives a surjection
$H^i_{\mathfrak n}(R/\pi^rR)\twoheadrightarrow H^i_{\mathfrak n}(R/\pi R)$
for every $i\ge0$. Since $\pi$ is $R$-regular, it is a surjective element in the sense of~\cite[Definition~3.1]{MQ}. Hence $\pi\colon H^i_{\mathfrak n}(R)\twoheadrightarrow H^i_{\mathfrak n}(R)$ for every $i$ by~\cite[Proposition~3.3]{MQ}.

Local duality over $S_{\mathfrak q}$~\cite[Corollary~3.5.9]{BH} and localization of Ext give
\[
 H^{\dim S_{\mathfrak q}-c-1}_{\mathfrak n}(R)\cong\operatorname{Hom}_{S_{\mathfrak q}}\!\bigl(\Ext^{c+1}_{S_{\mathfrak q}}(R,(\omega_S)_{\mathfrak q}),E\bigr)\cong\operatorname{Hom}_{S_{\mathfrak q}}(M_{\mathfrak q},E),
\]
where $E$ is the injective hull of the residue field of $S_{\mathfrak q}$. The isomorphism is $S_{\mathfrak q}$-linear, and multiplication by $\pi$ on the last module is the dual of $\pi\colon M_{\mathfrak q}\to M_{\mathfrak q}$.
Hence this dual map is surjective.

As $E$ is injective, dualizing $0\to(0:_{M_{\mathfrak q}}\pi)\to M_{\mathfrak q}\xrightarrow{\pi}M_{\mathfrak q}$ gives the exact sequence
\[
 \operatorname{Hom}_{S_{\mathfrak q}}(M_{\mathfrak q},E)\xrightarrow{\pi}\operatorname{Hom}_{S_{\mathfrak q}}(M_{\mathfrak q},E)\longrightarrow\operatorname{Hom}_{S_{\mathfrak q}}((0:_{M_{\mathfrak q}}\pi),E)\longrightarrow0.
\]
The first map is surjective, so $\operatorname{Hom}_{S_{\mathfrak q}}((0:_{M_{\mathfrak q}}\pi),E)=0$. A nonzero finite $S_{\mathfrak q}$-module has the residue field as a quotient and hence has a nonzero map to $E$. Therefore $(0:_{M_{\mathfrak q}}\pi)=0$.
\end{proof}

We now apply Theorem~\ref{thm:rees} to the order filtration on the Ehrhart ring.
If the harmonic algebra is finitely generated and Cohen--Macaulay, the following corollary proves the canonical module assertion of Conjecture~\ref{conj:RR} and the reciprocity formula in~\cite[Conjecture~1.1(iii)]{RR}.
These conclusions hold for rational polytopes and arbitrary coefficient fields.

\begin{cor}\label{cor:canonical-rees}
Let $P$ be a rational polytope of dimension $d$ and $\kk$ a field. If $\Harm_P$ is finitely generated, then $\omega_{\Rees_P}\cong\Rint_P(0,1-d)$ as bigraded $\Rees_P$-modules and there is a bihomogeneous injection
\begin{equation}\label{eq:comparison}
 \iota_P\colon\Hint_P(0,-d)\hookrightarrow\omega_{\Harm_P}
\end{equation}
that is an isomorphism on the Cohen--Macaulay locus of $\Harm_P$. If $\Harm_P$ is also Cohen--Macaulay, then $\iota_P$ is an isomorphism and the Hilbert series satisfy the rational function identity
$$q^d\overline{\mathrm E}_P(t,q)=(-1)^{d+1}\mathrm E_P(t^{-1},q^{-1}).$$
\end{cor}
\begin{proof}
Apply Theorem~\ref{thm:rees} to $A_P$ and $\Aint_P$. After identifying the associated graded objects, we have $\omega_{\Rees_P}\cong\Rint_P(0,\alpha)$ and $\Hint_P(0,\alpha-1)\hookrightarrow\omega_{\Harm_P}$.

Choose a basis of $\mathbb Z^N$ that extends one of the saturated lattice $\Span_{\mathbb R}(P-P)\cap\mathbb Z^N$. In the resulting coordinates, write $P=Q\times\{b\}$ with $Q\subseteq\mathbb R^d$ full-dimensional and $b\in\mathbb Q^{N-d}$. The Laurent monomial substitution preserves the ideal $(X_1-1,\ldots,X_N-1)$ and thus the order filtration.

Let $e$ be the least positive integer such that $eb\in\mathbb Z^{N-d}$. If $mb\in\mathbb Z^{N-d}$, then $m=en$. Projection by $(v,neb)\mapsto v$ takes the lattice points of $mP$ bijectively to those of $n(eQ)$ and restricts to a bijection on relative interior lattice points. The last coordinates contribute the same Laurent monomial to each term. This monomial has constant term one at the torus identity, so removing it preserves the lowest parts. The harmonic spaces for $P$ in degree $en$ are therefore those for $eQ$ in degree $n$.

Apply Lemma~\ref{lem:harmonic-chart} to $eQ$ with dilation variable $Y=y_0^e$ of bidegree $(e,0)$. For $r\gg0$,
we have
\begin{equation}\label{eq:intrinsic-chart}
 s=Y^r\in\Hint_P,\qquad (\Harm_P)_s=\kk[Y^{\pm1},y_1,\ldots,y_d],\qquad (\Hint_P)_s=(\Harm_P)_s .
\end{equation}
After inverting $s$, the comparison is an isomorphism by regularity of $(\Harm_P)_s$. In its source, the free generator $1$ has harmonic degree $1-\alpha$. In the target, a canonical generator has harmonic degree $d$, obtained by adding the harmonic degrees of $Y,y_1,\ldots,y_d$. A unit is a scalar times a power of $Y$, so changing the generator does not change its harmonic degree. Hence $1-\alpha=d$.

When $\Harm_P$ is Cohen--Macaulay, $\iota_P$ identifies the two modules. With $\dim\Harm_P=d+1$, Hilbert-series duality~\cite[Theorem~6.1\textup{(ii)}]{Sta78} reads
\[
 q^d\overline{\mathrm E}_P(t,q)=\Hilb(\omega_{\Harm_P};t,q)
   =(-1)^{d+1}\mathrm E_P(t^{-1},q^{-1}).
\]
Both series are rational by finite generation. 
\end{proof}

\section*{Acknowledgements}
I thank Masato Konoike and Koichiro Tani for listening to me explain the proof of Theorem~\ref{thm:rees}. I was supported by JSPS KAKENHI Grant Number JP25KJ1744.

\section*{Declaration of generative AI use}
I learned of the conjecture of Reiner and Rhoades on the canonical module of the harmonic algebra~\cite[Conjecture~5.5(iii)]{RR} while working on~\cite{KMT}. I then formulated a more general statement on canonical modules of associated graded rings.

I used ChatGPT (OpenAI) to work out and draft the proof. I then checked the argument and revised it for this paper. I also used ChatGPT to work through computations and find references. It helped me write and revise parts of the exposition. I take responsibility for the mathematics and the text.

\end{document}